\documentclass[11pt,reqno]{amsart}
\usepackage[T1]{fontenc}
\usepackage[utf8]{inputenc}
\usepackage{lmodern}
\usepackage[margin=1.2in]{geometry}
\usepackage{amsmath,amssymb,amsthm,mathtools,booktabs,microtype,tikz}
\usepackage[hidelinks]{hyperref}
\newtheorem{thm}{Theorem}
\newtheorem{prop}[thm]{Proposition}

\newcommand{\Z}{\mathbb{Z}}\newcommand{\R}{\mathbb{R}}\newcommand{\Q}{\mathbb{Q}}\newcommand{\F}{\mathbb{F}}
\newcommand{\ip}[2]{\langle #1,#2\rangle}
\newcommand{\one}{\mathbf{1}}
\title[Five points and the golden ratio on $E_8$]{Five points and the golden ratio on \texorpdfstring{$E_8$}{E8}}
\author{Daniele Corradetti}
\address{Grupo de F\'\i sica Matem\'atica, Instituto Superior T\'ecnico, Av. Rovisco Pais, 1049-001 Lisboa, Portugal}
\email{danielecorradetti@tecnico.ulisboa.pt}
\address{Departamento de Matem\'atica, Universidade do Algarve, Campus de Gambelas, 8005-139 Faro, Portugal}
\email{a55499@ualg.pt}
\begin{document}
\begin{abstract}
The Okubo product on the $E_8$ lattice can be written with nine points and the areas of their triangles, while the golden ratio enters the same lattice through the icosians and the group $H_4$. The two pictures seem to have nothing in common, since the symmetries of the first have order $216$ and contain no element of order five. We show that they are joined by triality. If we choose five of the nine points, the Okubo product turns the choice into two operators on $E_8$ that satisfy the equation of the golden ratio. The nine points produce $504$ golden structures. If all the sublattices of type $A_4$ are allowed, and not only those supported on five points, the same construction gives all the $48384$ golden structures of $E_8$, each one from exactly one pair of orthogonal $A_4$. Five is not isolated: three points give the Eisenstein integers, and seven points give the integers of the field generated by the square root of minus seven. The square root is always the one of the quadratic Gauss sum, and this is not a coincidence, since the operators are themselves Gauss sums made with the cyclic orders of the chosen points.
\end{abstract}
\maketitle

\section{Introduction and motivations}
The lattice $E_8$ is the meeting point of many symmetries that do not talk to each other. One of them is golden. The icosians, i.e., the quaternions with coefficients in $\Z[\varphi]$ generated by the binary icosahedral group, form a copy of $E_8$ \cite{CS99,Wi86}, and in this way the $240$ roots become two concentric copies of the $600$-cell, the polytope of the group $H_4$. This is the origin of the projections from $E_8$ to four-dimensional quasicrystals \cite{ES87}. Clifford algebras have already been used to explain this link: Dechant \cite{De17} obtains the $240$ roots from the double cover of the $120$ elements of the icosahedral group $H_3$, inside the eight-dimensional Clifford algebra of the three-dimensional space. Another symmetry is ternary. The lattice $E_8$ is closed under the Okubo product \cite{Cor26,CM26}, which can be defined on the functions on nine points, those of the affine plane over $\F_3$: the coefficient of three points is $1$, $-1$ or $0$ according to whether the area of their triangle is $0$, $1$ or $2$ \cite{CorNP}.

At first sight the two worlds are incompatible. The automorphisms of the integral Okubo algebra are $216=2^3\cdot 3^3$, so that none of them has order five, while order five is the heart of $H_4$. Nevertheless, in this work we show that the golden ratio is already contained in the nine points, and that the Okubo product is what brings it to light. It is enough to choose five of them. With respect to \cite{De17} the direction is the opposite one: the icosahedral symmetry is not the starting point, and the Clifford algebra is the one of the lattice $E_8$ itself.

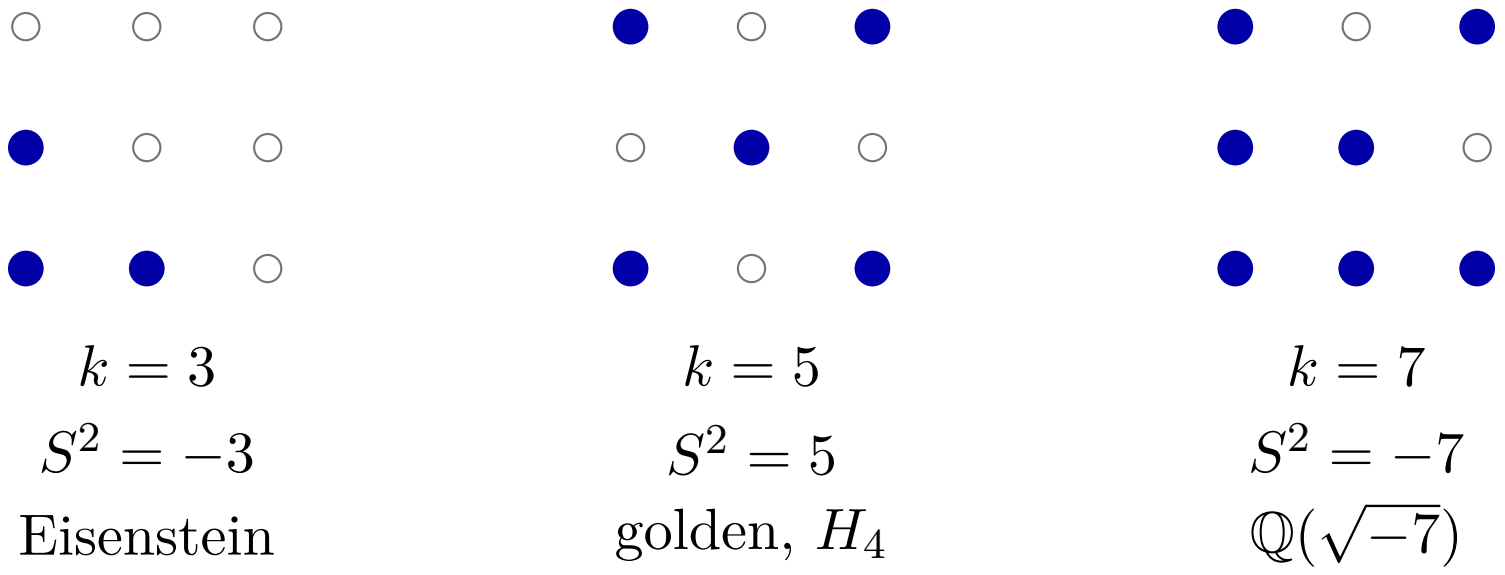
\begin{figure}[h]
\centering
\begin{tikzpicture}[scale=.8]
\def\dots#1{\foreach \x in {0,1,2}\foreach \y in {0,1,2}\draw[black!55,fill=white] (\x,\y) circle (3.2pt); \foreach \p in {#1}\fill[blue!65!black] \p circle (4.2pt);}
\begin{scope}\dots{(0,0),(1,0),(0,1)}\node at (1,-.8){$k=3$};\node at (1,-1.5){$S^2=-3$};\node at (1,-2.2){Eisenstein};\end{scope}
\begin{scope}[xshift=5cm]\dots{(1,1),(0,0),(2,2),(0,2),(2,0)}\node at (1,-.8){$k=5$};\node at (1,-1.5){$S^2=5$};\node at (1,-2.2){golden, $H_4$};\end{scope}
\begin{scope}[xshift=10cm]\dots{(1,1),(0,0),(2,2),(0,2),(2,0),(1,0),(0,1)}\node at (1,-.8){$k=7$};\node at (1,-1.5){$S^2=-7$};\node at (1,-2.2){$\Q(\sqrt{-7})$};\end{scope}
\end{tikzpicture}
\caption{Choose an odd number $k$ of the nine points. The Okubo product turns the choice into an operator $S$ of $E_8$ with $S^2=\pm k\equiv1$ modulo $4$. Only the number of points matters for the ring, not their position.}\label{fig}
\end{figure}

The mechanism is simple to describe. A set of $k$ points has nothing irrational in it: it only separates the functions supported on the set from the others, and this gives a rational reflection $J$ of the space. Triality associates to $J$ two other operators, and in these the square root of $\pm k$ appears. In particular, for five points,
\begin{equation}\label{eq:intro}
5\,J(x*y)=S'(x)*S(y),\qquad S^2=S'^2=5,
\end{equation}
so that one could say that two golden structures multiply to a rational one.

The tools are classical and we want to be clear on what is not new. That $E_8$ is a lattice over the Eisenstein integers, over $\Z[\varphi]$ and over the integers of $\Q(\sqrt{-7})$ is well known \cite{CS99,Wi09}, as is the fact that the centre of an even Clifford algebra is governed by the discriminant \cite{Kn91,KMRT}. At the level of finite groups, the simple group $O_8^+(2)$ has three classes of maximal subgroups $(A_5\times A_5){:}2^2$ of index $12096$ \cite{ATLAS}, and Theorem~\ref{thm:all} can be seen as their arithmetic meaning. To our knowledge, what is new is the rule that goes from the subsets of the nine points to these structures through the Okubo product, the expression of the operators as Gauss sums (Proposition~\ref{prop:gauss}), and the resulting description of all the golden structures of $E_8$.

It is useful to separate from the beginning two numbers. The golden structures that come from the nine points are $504$, i.e., four for each of the $126$ choices of five points. The golden structures of $E_8$ are $48384$, and to reach them all one has to leave the nine points and use every sublattice $A_4$. The first statement belongs to the Okubo algebra, the second one to the lattice and to triality.

\section{From points to square roots}
We recall the product. Let $W$ be the space of the real functions with sum zero on $\F_3^2$, with the scalar product $\ip xy=\sum x_py_p$ and the norm $n(x)=\frac12\ip xx$. Inside $W$ the lattice $L=E_8$ is generated by the differences $\delta_p-\delta_q$, that form an $A_8$, and by the functions $\one_S-\frac13\one$ with $|S|=3$. The Okubo product $*$ on $L$ satisfies
\begin{equation}\label{eq:sym}
\ip{x*y}{z}=\ip{x}{y*z},\qquad (x*y)*x=x*(y*x)=n(x)\,y .
\end{equation}
Everything that follows uses only (\ref{eq:sym}). The nine points enter in the choice of the sublattices.

Because of (\ref{eq:sym}), for every $v\in L$ the operator $\gamma_v(y,z)=(v*z,\,y*v)$ on $L\oplus L$ has square $n(v)$. Hence the Clifford algebra of $(L,n)$ acts on $L\oplus L$, and its even part $C_0(L)$ acts on each of the two copies of $L$. This is the usual presentation of triality by symmetric compositions \cite{KMRT}; note that no denominators are needed.

Let now $P$ be a set of $k=2m+1$ points and let $A_P\cong A_{2m}$ be the lattice of the integral functions with sum zero supported on $P$. If $P=\{p_0,\dots,p_{2m}\}$ and $d_i=\delta_{p_i}-\delta_{p_0}$, we define
\begin{equation}\label{eq:S}
\Sigma_P=2^m\,d_1\wedge d_2\wedge\dots\wedge d_{2m}\ \in\ C_0(A_P)\otimes\Q ,
\end{equation}
where the wedge is the antisymmetrised Clifford product. In other words $\Sigma_P$ is the volume of the simplex with vertices in $P$. We call $S_P$ and $S'_P$ the operators by which $\Sigma_P$ acts on the first and on the second copy of $L$. They depend on the order of the points only by a common sign. Finally let $J_P$ be the isometry of $W$ equal to $-1$ on $A_P$ and to $1$ on its orthogonal, and put
\begin{equation}
k^*=(-1)^{(k-1)/2}\,k ,
\end{equation}
that is, $k^*=-3,5,-7$ for $k=3,5,7$. This is the square of the quadratic Gauss sum modulo $k$, when $k$ is prime.

\begin{thm}\label{thm:main}
Let $P$ be a set of $k$ points with $k=3,5,7$. Then
\begin{enumerate}
\item $S_P^2=S_P'^2=k^*$, and both $\frac12(1+S_P)$ and $\frac12(1+S'_P)$ map $E_8$ into itself. Hence $P$ gives two structures of $\Z\bigl[\tfrac{1+\sqrt{k^*}}2\bigr]$-module on $E_8$.
\item These structures are linked by the product, since for all $x,y$
\begin{equation}\label{eq:triple}
k\,J_P(x*y)=S'_P(x)*S_P(y).
\end{equation}
\end{enumerate}
\end{thm}
\begin{proof}
\emph{The square.} Add to $W$ the constant functions, extend the norm, and let $f_i=\delta_{p_i}$ in the Clifford algebra of $\R^9$. These are orthogonal and $f_i^2=\frac12$. Let $\omega=f_0f_1\cdots f_{2m}$ and $s=\sum f_i$. Since the number of factors is odd, $\omega$ commutes with all the $f_i$, and reordering the factors gives $\omega^2=(-1)^m2^{-(2m+1)}$, while $s^2=\frac k2$. On the other hand $\omega=f_0\wedge d_1\wedge\dots\wedge d_{2m}$. The vector $s$ is orthogonal to all the $d_i$ and lies in the span of the $f_i$, so that $s\,\omega$ is the contraction $\frac12\,d_1\wedge\dots\wedge d_{2m}$. Therefore $\Sigma_P=2^{m+1}s\,\omega$ and
\begin{equation}
\Sigma_P^2=2^{2m+2}\cdot\frac k2\cdot\frac{(-1)^m}{2^{2m+1}}=k^* .
\end{equation}

\emph{Integrality.} We show that $\frac12(1+\Sigma_P)$ belongs to $C_0(A_P)$, which acts on $L$ since $A_P\subset L$. It is enough to look at one prime $\ell$ at a time. If $\ell$ is odd, the antisymmetrised product in (\ref{eq:S}) is a combination of products of the $d_i$ with coefficients whose denominators are powers of two, and we are done. If $\ell=2$, the determinant of $A_P$ is $k$, that is odd. Thus $A_P\otimes\Z_2$ is a regular quadratic lattice of even rank, and by \cite[Ch.~IV]{Kn91} the centre of its even Clifford algebra is an étale quadratic algebra over $\Z_2$, i.e., it contains all the integral elements of its algebra of fractions. The element $\Sigma_P$ is a multiple of the volume element and generates the centre over $\Q_2$. Since $k^*\equiv1$ modulo $4$, the element $\frac12(1+\Sigma_P)$ satisfies the integral equation $t^2-t+\frac{1-k^*}4=0$, and it is in $C_0(A_P)\otimes\Z_2$.

\emph{The product.} The volume element of $A_P$, that has even rank, anticommutes with the vectors of $A_P$ and commutes with those orthogonal to $A_P$. Hence $\Sigma_P\gamma_v=\gamma_{J_Pv}\Sigma_P$, and applying this to $(0,z)$ we have
\begin{equation}\label{eq:first}
S_P(v*z)=J_P(v)*S'_P(z).
\end{equation}
By (\ref{eq:sym}) the transpose of $y\mapsto u*(y*v)$ is $y\mapsto v*(y*u)$, that is, the transposition reverses the Clifford products. It follows that $S_P^{T}=(-1)^mS_P$ and $S_PS_P^T=k$. Taking the scalar product of (\ref{eq:first}) with $S_P(w)$ we find $k\ip{v*z}{w}=\ip{J_P(v)}{S'_P(z)*S_P(w)}$. The left-hand side is $k\ip{v}{z*w}$ and $J_P$ is symmetric, from which (\ref{eq:triple}) follows.
\end{proof}

The theorem holds for every symmetric composition on $E_8$, and hence for the para-octonions too. What the Okubo product adds is the stage: the nine points are intrinsic to it \cite{CorNP}, while in the para-octonionic world there is no natural set of nine points to choose from. It is worth noting also the two extreme cases. For $k=1$ there is nothing to do, and for $k=9$ the lattice $A_8$ has full rank, $k^*=9$ is a square and $S_P$ is just $\pm3$. The irrationality lives in the middle.

\subsection*{The operators as Gauss sums.} The number $k^*$ suggests that a Gauss sum is hidden in $S_P$, and in fact it can be made visible. Let $c$ be a cyclic order of the $k$ points of $P$, i.e., one of the $(k-1)!$ cycles of length $k$. As an isometry of $A_P$ it is a product of $2m$ reflections in roots, and the product of the same roots in $C_0(A_P)$ is defined up to sign. Since $k$ is odd, one and only one of the two signs gives an element of order $k$, that we call $g_c$. It acts on the first copy of $L$ as an isometry of the lattice. Let $e_c$ be the orthogonal projection on the vectors fixed by $g_c$, and let $\left(\frac ak\right)$ be the Legendre symbol.

\begin{prop}\label{prop:gauss}
Let $k=3,5,7$. For every cyclic order $c$ of $P$ there is a sign $\varepsilon(c)$ such that
\begin{equation}\label{eq:gauss}
\sum_{a=1}^{k-1}\Bigl(\frac ak\Bigr)\,g_c^{\,a}=\varepsilon(c)\,S_P\,(1-e_c),
\end{equation}
where $e_c=0$ if $k=3,5$, while $e_c$ has rank two if $k=7$. Moreover, in all cases
\begin{equation}\label{eq:average}
S_P=\frac{2^m}{(k-1)!}\sum_c\varepsilon(c)\,g_c .
\end{equation}
The same holds for $S'_P$ on the second copy, with the same signs.
\end{prop}
\begin{proof}
Let $\zeta=e^{2\pi i/k}$. On $A_P\otimes\R$ the cycle $c$ is the sum of $m$ rotations of angles $2\pi j/k$ with $j=1,\dots,m$. Hence the eigenvalues of $g_c$ on the spinors of $A_P$ are $\zeta^b$ with $b=\frac12(\pm1\pm2\dots\pm m)$, where $\frac12$ is taken modulo $k$. On the other hand $\Sigma_P$ is a multiple of the product of the volumes of the $m$ planes, so that it is equal to $\sqrt{k^*}$ or to $-\sqrt{k^*}$ according to the parity of the number of minus signs. We list the exponents $b$ for the two parities:
\begin{equation}\label{eq:list}
k=3:\ \{2\},\{1\};\qquad k=5:\ \{4,1\},\{2,3\};\qquad k=7:\ \{3,5,6,0\},\{4,2,1,0\}.
\end{equation}
In each case one parity contains the quadratic residues and the other one the non-residues, apart from the exponent zero. The classical formula $\sum_a\left(\frac ak\right)\zeta^{ab}=\left(\frac bk\right)\sqrt{k^*}$ then gives (\ref{eq:gauss}). As a module over $C_0(A_P)$ the space $L\otimes\mathbb{C}$ is the sum of $2^{3-m}$ copies of each of the two half-spin representations, from which the rank of $e_c$ follows.

For (\ref{eq:average}), note that the even permutations of $P$ preserve $\varepsilon$, since their lifts commute with $\Sigma_P$, while the odd ones reverse it. The sum $\sum_c\varepsilon(c)g_c$ commutes with the lifts of the even permutations, which act irreducibly on the half-spin representations, and it is therefore a scalar on each of them. The trace of $g_c$ on the two representations is given by the sums of the $\zeta^b$ in (\ref{eq:list}), whose difference is $\pm\sqrt{k^*}$. Since the two signs of $\varepsilon$ are taken by the same number of cycles and the dimension is $2^{m-1}$, the scalar is $\pm\frac{(k-1)!}{2^m}\sqrt{k^*}$, with the sign of $\Sigma_P$.
\end{proof}

For five points the result is particularly transparent. Since $1+g+g^2+g^3+g^4=0$, choosing the cyclic order with $\varepsilon(c)=1$ the golden ratio on $E_8$ becomes
\begin{equation}
\Phi=\tfrac12(1+S_P)=-(g_c^{\,2}+g_c^{\,3}),
\end{equation}
which is the elementary formula $\varphi=-(\zeta^2+\zeta^3)$ of the regular pentagon. In other words, five points in a circle know the golden ratio, and the product transports this knowledge to the lattice. For seven points a single cyclic order is not enough, because it leaves a plane fixed, and only the average over all the orders gives the operator. In (\ref{eq:average}) the sum is divided by $1$, $6$ and $90$ for $k=3,5,7$.

\section{Five points and \texorpdfstring{$H_4$}{H4}}
Let us look closer at the case $k=5$. Here $A_P\cong A_4$ and its orthogonal in $E_8$ is another $A_4$, so that five points cut $E_8$ in two equal halves. The operator
\begin{equation}
\Phi=\tfrac12(1+S_P),\qquad \Phi^2=\Phi+1,
\end{equation}
is the multiplication by the golden ratio. It is symmetric, with two eigenspaces of dimension four. By direct calculation $\ip{r}{\Phi r}$ is equal to $2$ for $120$ roots and to $0$ for the other $120$. Writing $r=r_++r_-$ along the eigenspaces, this means that $|r_+|^2$ is equal to $2\varphi/\sqrt5$ or to $2\varphi^{-1}/\sqrt5$. We then recover the well-known picture of two $600$-cells whose radii have ratio $\varphi$.

We say that an operator $\Phi$ on $E_8$ is a \emph{golden structure} if it is symmetric, preserves the lattice and satisfies $\Phi^2=\Phi+1$. The isometries of $E_8$ that commute with it form a group $W_\Phi$. In order to see what they are, we have to pass from the operator to a lattice over $\Z[\varphi]$. This is well known, see \cite[Section~2]{Ne13}, and we recall the argument. The operator makes $E_8$ a module over $\Z[\varphi]$, which is free of rank four. The number $\varphi\sqrt5$ is positive together with its conjugate, so that there is one and only one form $h$ with values in $\Q(\sqrt5)$, bilinear over this field and positive definite in both embeddings, such that
\begin{equation}\label{eq:h}
\ip{\alpha x}{y}=\operatorname{Tr}\Bigl(\frac{\alpha\,h(x,y)}{\varphi\sqrt5}\Bigr)\qquad\text{for all }\alpha\in\Q(\sqrt5).
\end{equation}
Since $\frac1{\sqrt5}\Z[\varphi]$ is the dual of $\Z[\varphi]$ for the trace, the unimodularity of $E_8$ over $\Z$ is equivalent to that of $h$ over $\Z[\varphi]$. Finally $h$ is even, i.e., $h(x,x)\in2\Z[\varphi]$. To see this it is enough that $\ip{\Phi x}{x}$ is even, and this is true since $\Phi=\Phi^2-1$ gives $\ip{\Phi x}{x}=\ip{\Phi x}{\Phi x}-\ip xx$. By a theorem of Maass \cite{Ma41}, see also \cite{Ne13}, there is only one even unimodular lattice of rank four over $\Z[\varphi]$, that of the icosians. Therefore two golden structures are always conjugate under $W(E_8)$, and $W_\Phi$ is the group $W(H_4)$ of order $14400$ \cite{CS99,Wi86}. One could ask how many golden structures can be obtained by triality if, instead of the nine points, any sublattice $A_4$ is allowed. The answer is all of them.

\begin{thm}\label{thm:all}
There are $48384$ golden structures on $E_8$, and $12096$ unordered pairs $\{X,X^\perp\}$ of orthogonal sublattices of type $A_4$. Every pair gives exactly four golden structures, namely $\frac12(1\pm S)$ and $\frac12(1\pm S')$, and every golden structure is obtained from one and only one pair.
\end{thm}
\begin{proof}
All the sublattices $A_4$ of $E_8$ are conjugate under $W(E_8)$, and the stabiliser of a pair has order $120^2\cdot4=57600$ \cite{CS99}, so that the pairs are $696729600/57600=12096$. As we have just seen the golden structures are all conjugate, and their number is $696729600/14400=48384=4\cdot12096$. It is then enough to show that the structures obtained from the pairs are distinct.

The construction (\ref{eq:S}) makes sense for every $X\cong A_4$. Let $\Omega$ be the volume element of $E_8$ with $\Omega^2=1$, that acts as $1$ on one copy of $L$ and as $-1$ on the other. The product of the volume elements of $X$ and $X^\perp$ is a multiple of $\Omega$, and since both have square $5$ we have
\begin{equation}
\Sigma_X\Sigma_{X^\perp}=\pm5\,\Omega ,
\end{equation}
where the factor $5$ is the index of $X\oplus X^\perp$ in $E_8$. Multiplying by $\Sigma_X=5\,\Sigma_X^{-1}$ we find $\Sigma_{X^\perp}=\pm\Sigma_X\Omega$; therefore $X$ and $X^\perp$ give the same operators up to sign. Conversely, if two pairs give the same $S$ up to sign, then the elements $\Sigma_X/\sqrt5$ and $\Sigma_Y/\sqrt5$, that belong to the group $\mathrm{Spin}_8$, differ on the first copy of $L\otimes\R$ by a sign. Now an element of $\mathrm{Spin}_8$ which acts as a scalar on one half-spin representation is central, so that $J_X=\pm J_Y$ and the pairs coincide. The same is true for $S'$.

It remains to be shown that an $S$ is never an $S'$. Consider the kernel of $S$ on $L/5L$. Since $S^2=5$ and $S$ is a similarity of norm $5$ which preserves the unimodular lattice $L$, it coincides with the image and it is a totally isotropic subspace of dimension four. Thus it belongs to one of the two families of maximal isotropic subspaces, that are exchanged by the isometries of determinant $-1$. The Weyl group acts transitively on the $X$, and the stabiliser of $X$ contains reflections; hence the elements of determinant one are transitive as well, and all the $S$ belong to one family. On the other hand, if $r$ is a root in $X^\perp$, then (\ref{eq:first}) gives $S=\ell_r\,S'\,\ell_r^{-1}$, where $\ell_r(z)=r*z$ is an isometry of $L$. Its determinant does not depend on the vector $r$ of norm one, by continuity, and we can compute it on an idempotent $e$ of the Okubo algebra. By Petersson's construction \cite{KMRT} one has $e*z=\tau^2(\bar z)$, where $\tau$ is an automorphism of order three and $\bar z=\ip ze\,e-z$, so that the determinant is $(-1)^7=-1$. Thus all the $S'$ are in the other family.
\end{proof}

Let us state precisely what this implies for the groups. The group $W_\Phi$ acts on the two eigenspaces of $\Phi$ by two irreducible representations that are not equivalent, so that the rational operators which commute with $W_\Phi$ are only those of $\Q(\Phi)$. Among them the solutions of $t^2=t+1$ are $\Phi$ and $1-\Phi$. Hence the subgroups $W(H_4)$ of $W(E_8)$ that arise as centralisers of golden structures are $24192$, two for each pair of $A_4$, and $252$ of them come from the nine points. It is in this sense that $H_4$ is contained in $E_8$ here.

We can now read (\ref{eq:triple}) in this light. Three families of $12096$ objects are permuted by triality: the pairs of $A_4$, the left golden structures and the right golden structures, the last two up to the exchange of $\varphi$ with its conjugate $1-\varphi$. The first family is rational and crystallographic, with the symmetric group of five objects acting on each half. The other two are irrational and give rise to quasicrystals. It is quite surprising that they are the same thing. In particular, up to signs, the two icosahedral factors of the rotations of $H_4$ are nothing but the even permutations in the Weyl groups of the two $A_4$. In terms of eigenspaces the statement is even simpler: if $x$ and $y$ are eigenvectors of $S'_P$ and $S_P$ for the eigenvalue $\sqrt5$, or both for $-\sqrt5$, their product is supported in the rational subspace orthogonal to $A_P$; if the eigenvalues are different, their product is in the one spanned by $A_P$. Two golden directions multiply to a rational one.

The construction works for all the sublattices $A_2$ and $A_6$ as well, and the three cases can be counted together.

\begin{prop}\label{prop:count}
Let $k=2m+1$ with $k=3,5,7$. The sublattices $X\cong A_{2m}$ of $E_8$ form one orbit under $W(E_8)$, and they are $1120$, $24192$ and $34560$, respectively. The operators $\pm S_X$ and $\pm S'_X$ are all conjugate under $W(E_8)$. They are $4480$, $48384$ and $138240$, and the isometries of $E_8$ that commute with one of them form a group of order $155520$, $14400$ and $5040$.
\end{prop}
\begin{proof}
We build a basis of $X$ by choosing one after the other the roots $r_1,\dots,r_{2m}$ of a diagram of type $A_{2m}$. The isometries in $W(E_8)$ that fix the first $j$ of them are generated by the reflections in the roots orthogonal to them, and for $j=0,\dots,6$ they are the Weyl groups of
\begin{equation}\label{eq:chain}
E_8,\quad E_7,\quad E_6,\quad D_5,\quad A_4,\quad A_2+A_1,\quad A_1 .
\end{equation}
The roots that can be chosen at the next step are $240$, $56$, $27$, $16$, $10$, $6$, and these numbers are equal to the ratios of the orders of two consecutive groups in (\ref{eq:chain}). Thus each group acts transitively on the possible choices. It follows that the sublattices form one orbit, and since $A_{2m}$ has $2\,k!$ bases of this kind, their number is
\begin{equation}
\begin{gathered}\frac{240\cdot56}{12}=1120,\qquad \frac{240\cdot56\cdot27\cdot16}{240}=24192,\\ \frac{240\cdot56\cdot27\cdot16\cdot10\cdot6}{10080}=34560 .\end{gathered}
\end{equation}

If $g$ is a product of an even number of reflections in roots, the product of the same roots in $C_0(L)$ acts on the first copy of $L$ by an isometry $h$, and $h\,S_X\,h^{-1}=\pm S_{gX}$. Both signs occur, because the product of a reflection in a root of $X$ and of one in a root of $X^\perp$ preserves $X$ and changes the sign of $\Sigma_X$. Hence all the operators $\pm S_X$ are conjugate. By (\ref{eq:first}) with a root $r\in X^\perp$, which exists in the three cases, the isometry $\ell_r$ conjugates $S'_X$ to $S_X$. The arguments of Theorem~\ref{thm:all} apply with $k$ in place of $5$: the operator $S_X$ determines $J_X$ up to sign, and no $S_X$ is an $S'_Y$ since the kernels modulo $k$ belong to different families. For $k=3,7$ the lattices $X$ and $X^\perp$ have different ranks, thus $J_X$ determines $X$, and the number of operators is four times that of the sublattices. For $k=5$ it is twice, because $X$ and $X^\perp$ give the same operators. Dividing $696729600$ by these numbers we find the orders of the groups.
\end{proof}

We collect the numbers in Table~\ref{tab}.

\begin{table}[t]
\centering
\begin{tabular}{cccccc}
\toprule
$k$ & sublattice & how many & ring & $\pm S,\pm S'$ & commuting isometries\\\midrule
$3$ & $A_2$ & $1120$ & $\Z[\frac{1+\sqrt{-3}}2]$ & $4480$ & $155520$\\
$5$ & $A_4$ & $24192$ & $\Z[\varphi]$ & $48384$ & $14400$, i.e., $W(H_4)$\\
$7$ & $A_6$ & $34560$ & $\Z[\frac{1+\sqrt{-7}}2]$ & $138240$ & $5040$, i.e., $2.A_7$\\
\bottomrule
\end{tabular}
\vspace{2mm}
\caption{Synoptic table of the three cases. The operators are counted on the whole of $E_8$; those that come from the nine points are $336$, $504$ and $144$.}\label{tab}
\end{table}

\section{What remains of the Okubo symmetry}
The nine points give $126$ choices of five, and $504$ golden structures. The $216$ automorphisms of the integral Okubo algebra, i.e., the affine maps with determinant one, permute them. Let us see how much symmetry is left. The four points that are not chosen can be of two kinds: either they contain a line, and this happens $72$ times, or they are the vertices of a parallelogram, $54$ times.

\begin{prop}\label{prop:stab}
The automorphisms of the integral Okubo algebra that commute with a golden structure coming from five points form a group of order $3$ if the four remaining points contain a line, and of order $2$ if they are a parallelogram.
\end{prop}
\begin{proof}
An automorphism $g$ of the product sends $\Sigma_P$ to $\pm\Sigma_{gP}$ according to the sign of the permutation of the points, and by Theorem~\ref{thm:all} it commutes with $S_P$ if and only if $gP=P$ and $g$ is an even permutation of $P$. In the first case the four points are a line and a point $q$. A map that fixes $q$ and preserves a line not through $q$ is linear, with $q$ as origin, and fixes the linear form that is equal to $1$ on the line; the maps of this kind with determinant one are a group of order three, and they act on $P$ as even permutations. In the second case we can take as origin the centre of the parallelogram, whose vertices are $\pm a,\pm b$. The maps of determinant one that preserve it are the powers of $a\mapsto b\mapsto-a$, a group of order four. Its generator permutes the five points of $P$, i.e., the centre and $\pm a\pm b$, as a cycle of length four, which is odd, while its square is even.
\end{proof}

Intriguingly, in the second case the generator of order four does not commute with $\Phi$ but exchanges it with $1-\Phi$. A symmetry of the nine points realises the Galois conjugation of the golden ratio.

\section{Conclusions and future developments}
We have shown that the golden ratio and the group $H_4$ are hidden in the nine points of the Okubo product, and that triality is the bridge. The symmetries of the two structures almost do not intersect, and yet each one produces the other: the product, the five points and the golden ratio are linked by a single formula. This suggests two directions. The first is to use (\ref{eq:triple}) to study the aperiodic sets obtained by projecting $E_8$ along the two eigenspaces, since the product of points of two such sets falls in a rational subspace. The second is to replace $E_8$ with other lattices with triality over larger rings, and to ask which square roots are produced there by the discriminant.

\section{Computer verification}
The programs, written in Python with integer arithmetic only and provided as ancillary files, construct the product from the areas and check on a basis of $E_8$ all the statements of Theorem~\ref{thm:main} for the $84+126+36$ subsets with $3$, $5$ and $7$ points. The identity (\ref{eq:gauss}) is checked for one cyclic order of each subset, and (\ref{eq:average}) for one subset of each size. They also generate the orbits of the operators and of the sublattices under $W(E_8)$, finding the numbers of Proposition~\ref{prop:count}, they check the numbers of roots used in its proof, and they confirm the determinant of $\ell_r$, the factor $5$ in the product $\Sigma_X\Sigma_{X^\perp}$, the case $k=9$ and the stabilisers of Proposition~\ref{prop:stab}.

\section*{Use of Generative AI}
This draft was developed, checked and polished with the aid of Claude Opus 5.6 following the specific requests of the Author.


\begin{thebibliography}{99}
\bibitem{ATLAS} Conway, J.H., Curtis, R.T., Norton, S.P., Parker, R.A., Wilson, R.A.: Atlas of Finite Groups. Clarendon Press, Oxford (1985)
\bibitem{CS99} Conway, J.H., Sloane, N.J.A.: Sphere Packings, Lattices and Groups, 3rd edn. Springer, New York (1999)
\bibitem{Cor26} Corradetti, D.: Integral elements of Okubo algebra and the $E_8$-lattice. arXiv:2605.09333 (2026)
\bibitem{CorNP} Corradetti, D.: Nine points, the area of triangles and the Okubo product on $E_8$. arXiv:2612.45207 (2026)
\bibitem{CM26} Corradetti, D., Marrani, A.: Integral orders for the Okubo algebra and idempotent geometries of the $E_8$ lattice. arXiv:2608.27762 (2026)
\bibitem{De17} Dechant, P.-P.: The $E_8$ geometry from a Clifford perspective. Adv. Appl. Clifford Algebras \textbf{27}, 397--421 (2017). \url{https://doi.org/10.1007/s00006-016-0675-9}
\bibitem{ES87} Elser, V., Sloane, N.J.A.: A highly symmetric four-dimensional quasicrystal. J. Phys. A \textbf{20}, 6161--6167 (1987). \url{https://doi.org/10.1088/0305-4470/20/18/016}
\bibitem{Kn91} Knus, M.-A.: Quadratic and Hermitian Forms over Rings. Springer, Berlin (1991). \url{https://doi.org/10.1007/978-3-642-75401-2}
\bibitem{KMRT} Knus, M.-A., Merkurjev, A., Rost, M., Tignol, J.-P.: The Book of Involutions. AMS Colloquium Publications, vol. 44. American Mathematical Society, Providence (1998)
\bibitem{Ma41} Maass, H.: Modulformen und quadratische Formen \"uber dem quadratischen Zahlk\"orper $R(\sqrt5)$. Math. Ann. \textbf{118}, 65--84 (1941). \url{https://doi.org/10.1007/BF01487355}
\bibitem{Ne13} Nebe, G.: Golden lattices. Contemp. Math. \textbf{587}, 157--165 (2013). \url{https://doi.org/10.1090/conm/587/11676}
\bibitem{Wi86} Wilson, R.A.: The geometry of the Hall--Janko group as a quaternionic reflection group. Geom. Dedicata \textbf{20}, 157--173 (1986). \url{https://doi.org/10.1007/BF00164397}
\bibitem{Wi09} Wilson, R.A.: The Finite Simple Groups. Graduate Texts in Mathematics, vol. 251. Springer, London (2009)
\end{thebibliography}
\end{document}